\documentclass[letterpaper,12pt]{article}
\usepackage[T1]{fontenc}
\usepackage[usenames,dvipsnames]{xcolor}
\usepackage{todonotes}
\usepackage{etoolbox}
\usepackage{comment}

\usepackage{float}
\usepackage{tabularx}
\usepackage{array}
\usepackage{multirow}
\usepackage{makecell}

\usepackage[longnamesfirst,numbers,sort&compress]{natbib}
\usepackage{lscape}
\usepackage{latexsym}
\IfFileExists{stmaryrd.sty}{\usepackage{stmaryrd}}{}
\usepackage{lmodern}
\usepackage{diagbox}
\usepackage{mathtools}
\usepackage{amssymb,amsmath,amsthm}
\usepackage{graphicx,tikz}
\usepackage{epsfig}
\usepackage{graphics}
\usepackage{amsfonts}
\usepackage{mathrsfs}
\usepackage{multicol}
\usepackage{booktabs}
\usetikzlibrary{positioning, shapes.geometric,calc, decorations.pathreplacing}

\usepackage[mathlines]{lineno}
\newcommand*\patchAmsMathEnvironmentForLineno[1]{%
 \expandafter\let\csname old#1\expandafter\endcsname\csname #1\endcsname
 \expandafter\let\csname oldend#1\expandafter\endcsname\csname end#1\endcsname
 \renewenvironment{#1}%
    {\linenomath\csname old#1\endcsname}%
    {\csname oldend#1\endcsname\endlinenomath}}%
\newcommand*\patchBothAmsMathEnvironmentsForLineno[1]{%
 \patchAmsMathEnvironmentForLineno{#1}%
 \patchAmsMathEnvironmentForLineno{#1*}}%
\AtBeginDocument{%
\patchBothAmsMathEnvironmentsForLineno{equation}%
\patchBothAmsMathEnvironmentsForLineno{align}%
\patchBothAmsMathEnvironmentsForLineno{flalign}%
\patchBothAmsMathEnvironmentsForLineno{alignat}%
\patchBothAmsMathEnvironmentsForLineno{gather}%
\patchBothAmsMathEnvironmentsForLineno{multline}%
}

\definecolor{brightmaroon}{rgb}{0.76, 0.13, 0.28}
\definecolor{linkblue}{rgb}{0, 0.337, 0.227}
\newrobustcmd{\onesub}{\mathord{\includegraphics{figs/one-sub}}}
\newrobustcmd{\leftup}{\mathord{\includegraphics{figs/left-up}}}

\usepackage[colorlinks=true,citecolor=black,linkcolor=black,urlcolor=blue]{hyperref}
\usepackage{seqsplit}
 
\newtheorem{prop}{Proposition}
\newtheorem{conjecture}{Conjecture}

\newtheorem{thm}{Theorem}

\newtheorem{lemma}{Lemma}
\newtheorem{example}{Example}
\newtheorem{rem}{Remark}
\newtheorem{prob}{Problem}
\newtheorem{construction}{Construction}

\renewenvironment{proof}[1][Proof]{%
  \par\pushQED{\qed}\noindent\textit{#1:}\quad\ignorespaces
}{%
  \popQED\par
}

\begin{document}
\title{Density of Zeros of Genus Polynomials in the Complex Plane}
\author{Yichao Chen\\
School of Mathematics\\
SuZhou University of Science and Technology\\
Suzhou, 215009, China\\
Email:~ycchen@hnu.edu.cn\\
Yan Yang\\
School of Mathematics\\
Tianjin University\\
Tianjin, 300354, China\\
Email:~yanyang@tju.edu.cn}


\maketitle
 
\begin{abstract}
We show that there exists a finite simple outerplanar graph of maximum degree at most three whose 
genus polynomial has a zero with positive real part, thereby disproving Mohar's   Stability Conjecture.  We also obtain new counterexamples to the Gross-Robbins-Tucker Log-Concavity Conjecture within the same graph class.
Finally, we establish that the union of the zero sets of the genus polynomials of graphs is dense in the complex plane.


\end{abstract}

\section{Introduction}

A graph $G=(V(G),E(G))$ consists of a finite nonempty vertex set $V(G)$
and an edge set $E(G)$. A graph is \emph{simple} if it has neither loops
nor multiple edges. In this paper, all graphs are finite and may have
loops and multiple edges. We let $v(G)=|V(G)|$ and $e(G)=|E(G)|$.

The \emph{degree} $d_G(v)$ counts the edge-ends incident
with $v$, with each loop contributing two, and the \emph{maximum degree}
is defined by $\Delta(G)=\max_{v\in V(G)}d_G(v)$.
A graph is \emph{cubic} if every vertex has degree three, and
\emph{subcubic} if $\Delta(G)\le 3$.

A \emph{forest} is a graph containing no cycles, and a \emph{tree}
is a connected forest. A tree is \emph{nontrivial} if it has at
least one edge. A vertex of degree one is called a \emph{leaf}.
A \emph{plane tree} is a tree with a specified plane embedding.

A \emph{rooted tree} $(T,v)$ is a tree $T$ with a distinguished
vertex $v$, called its \emph{root}. The \emph{parent} of a
non-root vertex is its neighbor on the unique path to the root.
The \emph{children} of a vertex are the vertices having it as
their parent. If $u$ is a child of $v$, the component of $T-v$
containing $u$, rooted at $u$, is called the \emph{child subtree}
at $u$. The \emph{height} of $(T,v)$ is the maximum number of
edges on a path from $v$ to a vertex of $T$.
The \emph{rooted star} $S_m$ consists of a root joined to $m$
other vertices.

Let $O_j$ denote a closed connected orientable surface of
genus $j$, where $O_0$ is the sphere and $O_1$ is the
torus. An \emph{embedding} of $G$ in $O_j$ represents
vertices by distinct points, non-loop edges by simple arcs
joining their endpoints, and loops by simple closed curves
through their incident vertices. Edge interiors are pairwise
disjoint and contain no vertex. An embedding is \emph{cellular},
or a \emph{2-cell embedding}, if every component of
$O_j\setminus G$ is an open disk. These components are the
\emph{faces}. The boundary of a face is a closed walk and may
repeat vertices or edges. Unless otherwise stated, every
embedding considered below is cellular and orientable.

If $\rho$ is such an embedding and $f(\rho)$ is its number of
faces, Euler's formula gives
\begin{equation}\label{eq:euler-genus}
v(G)-e(G)+f(\rho)=2-2j.
\end{equation}
The \emph{orientable genus} $\gamma(G)$ is the least $j$ for
which such an embedding exists. In particular, $G$ is
\emph{planar} if $\gamma(G)=0$.

A \emph{rotation} at a vertex is a cyclic order of its incident
edge-ends; the two ends of a loop are distinguished. A
\emph{rotation system} $\rho$ assigns one rotation to every
vertex. It determines an embedding in a closed oriented surface,
unique up to an orientation-preserving homeomorphism inducing
the identity on the graph~\cite{GrossTucker1987}.
Two embeddings are \emph{different} if their rotation systems
are different.

The \emph{genus polynomial} of $G$ is
\[
g_G(x)=\sum_{j\ge0}g_j(G)x^j,
\]
where $g_j(G)$ is the number of embeddings of genus $j$.
The sequence $(g_j(G))_{j\ge0}$ is called the
\emph{genus distribution} of $G$.  For a connected graph $G$, the total number of orientable
embeddings is given by
\begin{equation}\label{eq:rotation-total}
g_G(1)=\prod_{v\in V(G)}(d_G(v)-1)!.
\end{equation}
In particular, a cubic graph has $g_G(1)=2^{v(G)}$.
The isolated-vertex graph has genus polynomial $1$.
The smallest exponent with a nonzero coefficient is $\gamma(G)$,
and \eqref{eq:euler-genus} gives
\[
\deg g_G\le
\left\lfloor\frac{e(G)-v(G)+1}{2}\right\rfloor.
\]

All coefficients of $g_G$ are nonnegative integers, and at least
one is positive. Consequently
\begin{equation}\label{eq:positive-axis-nonvanishing}
g_G(x)>0\qquad\text{for every real }x>0.
\end{equation}
Every real zero is therefore nonpositive. For a planar graph,
$g_0(G)>0$, so every real zero is strictly negative.

Inserting a vertex of degree two into an edge is called
\emph{subdivision}. Since the new vertex has a unique rotation,
subdivision induces a genus-preserving bijection between the
rotation systems of the original and subdivided graphs.
Hence the genus polynomial remains unchanged.

Computing the genus polynomial of an arbitrary graph is generally difficult. 
Classical examples include the bouquets $B_n$, consisting
of one vertex and $n$ loops. Gross, Robbins, and
Tucker~\cite{Gross1989} used Jackson's
formula~\cite{Jackson1987} to determine their genus distributions. A related  celebrated enumeration
is the Harer--Zagier enumeration of orientable polygon
edge-pairings~\cite{HarerZagier1986}. Our paper involves the genus polynomials of outerplanar graphs.

 A nonnegative sequence $(a_j)_{j\geq 0}$ is \emph{log-concave} if
\[
a_j^2\geq a_{j-1}a_{j+1}
\qquad (j\geq 1).
\]
It is \emph{unimodal} if it is weakly increasing up to some index
and weakly decreasing thereafter. A log-concave sequence with no
internal zeros is unimodal.

In 1989, Gross, Robbins, and Tucker~\cite{Gross1989} proved
log-concavity for the genus distributions of bouquets and proposed
the following conjecture.

\begin{conjecture}(\cite{Gross1989})
\label{conj:LCGD}
The genus distribution of every graph is log-concave.
\end{conjecture}

By Newton's inequalities, a real-rooted polynomial with nonnegative
coefficients has a log-concave and unimodal coefficient sequence.
In 1997, Stahl~\cite{Stahl1997} proved that the genus polynomials
of several infinite families are real-rooted and proposed the
following conjecture.

\begin{conjecture}(\cite{Stahl1997})
\label{conj:real-rootedness}
The genus polynomial of every graph is real-rooted.
\end{conjecture}

In the same paper, Stahl asked whether the zeros of the genus
polynomials of bouquets and those of dipoles are each dense
on the negative real axis. Affirmative answers to both questions
were recently given in~\cite{ChenYangDraft}. These affirmative answers provide further motivation for
our work, in which we investigate whether the zeros of
genus polynomials are dense in the entire complex plane.

In 2007, Liu and Wang~\cite{LiuWang2007} proposed a counterexample
to Conjecture~\ref{conj:real-rootedness} using the generating matrix
for the $W_4$-linear family given by Stahl~\cite[Example~6.7]{Stahl1997}.
In 2008, Chen~\cite{Chen2008} identified an error in Stahl's example
and supplied a new generating matrix and initial vector.
The corrected genus polynomial of the graph in question has four
real zeros. Stahl published an erratum that same year~\cite{Stahl2008}.
In 2010, Chen and Liu~\cite{ChenLiu2010} disproved
Conjecture~\ref{conj:real-rootedness} by exhibiting two graphs
whose genus polynomials have nonreal zeros. In 2025, Carr, Dhaliwal, and Mohar~\cite{CarrDhaliwalMohar2025}
gave further examples of cubic graphs whose genus polynomials have
nonreal zeros.

Log-concavity continued to be studied for individual graph
families. In 2016, Gross, Mansour, Tucker, and Wang~\cite{GMTW2016}
developed local and combinatorial criteria for log-concavity.
By 2017, log-concavity had been established for the genus
distributions of dipoles and ladders~\cite{KL93,Stahl1997},
Ringel ladders~\cite{GMTWRingel2015}, and circular
ladders~\cite{ChenGrossMansour2015}.
In 2020, Chen, Gross, Mansour, and Tucker~\cite{CGMTLinear2020}
used recurrence relations to prove that the genus polynomials of
several linear graph families, including those built from open and
closed $(r,s)$-necklaces, are real-rooted and hence log-concave.
They also proved that the genus polynomials of a ladder-like sequence
are log-concave whenever its super-rung has Betti number at most
one~\cite{CGMTLadder2020}.

However, Conjecture~\ref{conj:LCGD} was recently disproved
by Mohar~\cite{Mohar2026}. More precisely, Mohar proved
that, for every integer $g\geq0$ and every integer $k\geq1$,
there exists a $4$-connected graph of genus $g$ whose
genus distribution has $k$ consecutive strictly
log-convex terms. In particular, the genus distribution
of such a graph may have arbitrarily many consecutive
terms violating log-concavity. Nevertheless, the genus distributions
of his counterexamples are unimodal. The following 
conjecture is stated
in~\cite[Conjecture~10]{Mohar2026}.

\begin{conjecture}(\cite{Mohar2026})
\label{conj:unimodality}
The genus distribution of every graph is unimodal.
\end{conjecture}

In a talk on genus distributions at the SiMEGG workshop at the
International Centre for Mathematical Sciences in Edinburgh on
June 30, 2026, Mohar presented the following conjecture, which he
dated to 2020.

\begin{conjecture}(\cite{MoharSiMEGG2026})
\label{conj:stability}
Every zero of the genus polynomial of a graph has nonpositive
real part.
\end{conjecture}

Following Mohar's convention, we call a polynomial \emph{stable}
if all its zeros lie in the closed left half-plane. A polynomial
is \emph{Hurwitz stable} if all its zeros lie in the open left
half-plane.

The density of zeros of graph polynomials has been studied
extensively for various graph classes. We mention here only
a few results. Sokal~\cite{Sokal2004} proved that chromatic roots,
taken over all graphs, are dense in the complex plane. For graphs
of bounded maximum degree, all chromatic roots lie in a common
disk whose radius depends only on the degree bound~\cite{Sokal2001}.
Perrett and Thomassen~\cite{PerrettThomassen2018} studied the
density of chromatic roots in minor-closed graph classes. Ok and Perrett~\cite{OkPerrett2018} obtained density results for
real zeros of the Tutte polynomial. A related question is which
regions of the complex plane contain no zeros for any graph in
a given class. Such zero-free regions have been studied for the
Ising partition function~\cite{PetersRegts2020} and the
independence polynomial~\cite{JerrumPatel2026}.

In this paper, we disprove Conjecture  \ref{conj:stability} by providing a counterexample. New counterexamples to Conjecture \ref{conj:LCGD} are also obtained within the same graph class.
We also establish that the union of the zero sets of genus polynomials of graphs
is dense in the complex plane.
 Our main results are stated as follows.

\begin{thm}\label{thm:stable}
There exists a simple outerplanar graph of maximum degree at
most three whose genus polynomial has a zero with
positive real part. In particular, the genus polynomial is not
stable.
\end{thm}
 
\begin{thm}\label{thm:full-density}
Let $\mathcal C$ be the class of 
simple outerplanar graphs of maximum degree at most three. The set
\[
\mathcal Z_{\mathcal C}:
=\bigcup_{G\in\mathcal C}\{\zeta\in\mathbb C:g_G(\zeta)=0\}.
\]
is dense in $\mathbb C$.
\end{thm}

Our paper is organized as follows. In Section 2, we establish some preliminary results needed for our subsequent proofs. 
 In Section 3, we prove Theorem \ref{thm:stable}, and establish the non-log-concavity of the genus distributions for a new family of graphs.
 In Section 4, we prove Theorem \ref{thm:full-density}, which shows that the union of the zero sets of genus polynomials is dense in the complex plane. Finally, in Section 5, we present several problems for further research.

\section{Preliminaries}

In this section, we first introduce the characteristic-tree construction of cubic outerplanar graphs and define the subforest matching-number polynomial. We then establish its connection with the genus polynomial and derive recursive formulas based on rooted trees.

\subsection{Outerplanar graphs and characteristic trees}
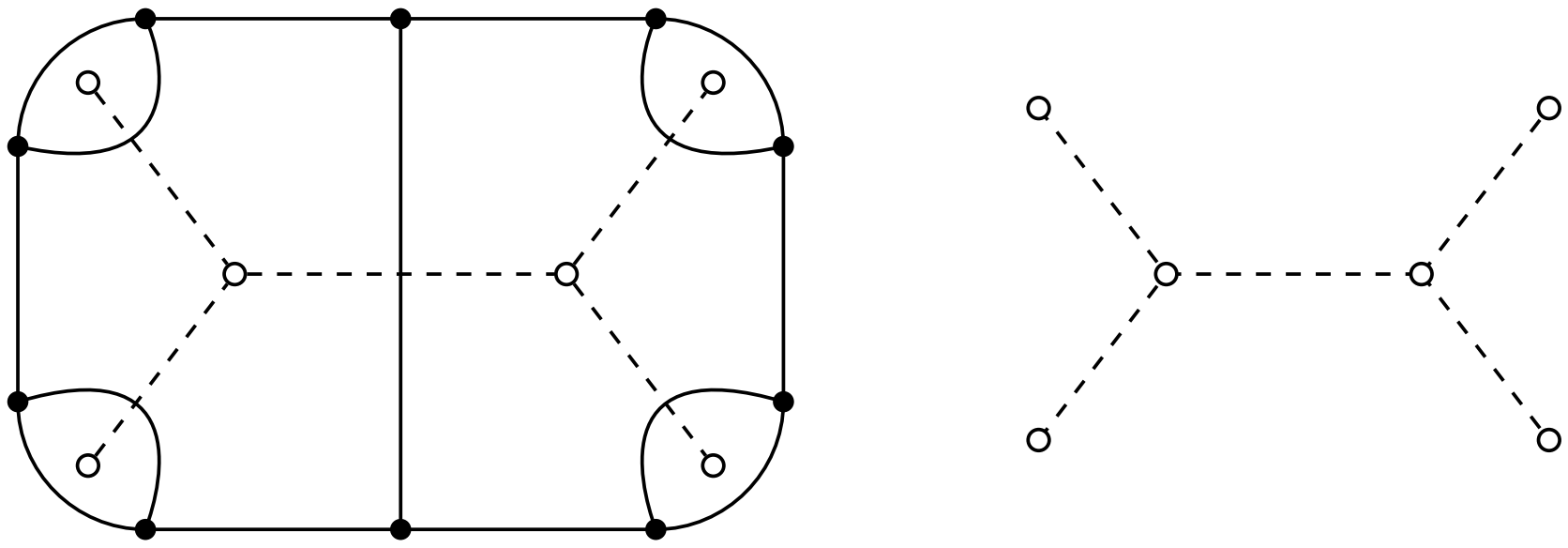
\begin{figure}[H]
    \centering
\begin{tikzpicture}[
    line width=0.7pt,
    blackvertex/.style={
        circle, fill=black, inner sep=1.5pt
    },
    whitevertex/.style={
        circle, draw=black, fill=white, inner sep=1.5pt
    },
    dashededge/.style={
        dashed, line width=0.7pt
    }, 
    xscale=0.9,yscale=0.9
]


\draw (1,4)--(5,4);
\draw (1,0)--(5,0);

\draw (3,0)--(3,4);

\draw (0,1)--(0,3);
\draw (6,1)--(6,3);


\draw (1,4)
    .. controls (0.45,4) and (0,3.55) .. (0,3);

\draw (0,1)
    .. controls (0,0.45) and (0.45,0) .. (1,0);

\draw (5,4)
    .. controls (5.55,4) and (6,3.55) .. (6,3);

\draw (6,1)
    .. controls (6,0.45) and (5.55,0) .. (5,0);

\draw (1,4)
    .. controls (1.15,3.7) and (1.35,2.7) .. (0,3);

\draw (0,1)
    .. controls (1.35,1.4) and (1.15,0.4) .. (1,0);

\draw (5,4)
    .. controls (4.85,3.7) and (4.65,2.7) .. (6,3);

\draw (6,1)
    .. controls (4.65,1.4) and (4.85,0.4) .. (5,0);

\foreach \x/\y in {
    0/3,0/1,
    1/4,3/4,5/4,
    1/0,3/0,5/0,
    6/3,6/1
}{
    \node[blackvertex] at (\x,\y) {};
}

\node[whitevertex] (A) at (0.55,3.5) {};
\node[whitevertex] (B) at (0.55,0.5) {};

\node[whitevertex] (C) at (1.7,2) {};
\node[whitevertex] (D) at (4.3,2) {};

\node[whitevertex] (E) at (5.45,3.5) {};
\node[whitevertex] (F) at (5.45,0.5) {};

\draw[dashed] (A)--(C);
\draw[dashed] (B)--(C);
\draw[dashed] (C)--(D);
\draw[dashed] (D)--(E);
\draw[dashed] (D)--(F);

\begin{scope}[xshift=8cm]

\draw[dashededge] (0,3.3)--(1,2);
\draw[dashededge] (0,0.7)--(1,2);
\draw[dashededge] (1,2)--(3,2);
\draw[dashededge] (3,2)--(4,3.3);
\draw[dashededge] (3,2)--(4,0.7);

\foreach \x/\y in {
    0/3.3,
    0/0.7,
    1/2,
    3/2,
    4/3.3,
    4/0.7
}{
    \node[whitevertex] at (\x,\y) {};
}

\end{scope}

\end{tikzpicture}
    \caption{A cubic outerplane graph and its characteristic tree. }\label{fig:Tree}  
 \end{figure}

A graph is \emph{outerplanar} if it admits a plane embedding in
which all vertices lie on the boundary of the unbounded face.
A graph together with a specified such embedding is an
\emph{outerplane graph}. For a $2$-connected cubic outerplane
multigraph, its \emph{characteristic tree} has one vertex for each
bounded face and one edge for each internal edge separating
two such faces, as in Figure \ref{fig:Tree}. It is the weak dual of the specified embedding.

Every nontrivial plane tree $T$ occurs as a characteristic
tree~\cite[Property~2.1]{ChenWang2017}. Let $T$ be a nontrivial plane tree. We construct a cubic outerplane graph $G_T$ as follows.
Replace each vertex $v$ of degree $d(v)$ by a cycle $C_{2d(v)}$;
when $d(v)=1$, use a digon consisting of two parallel edges.
Choose alternating edges of each cycle and label them by the
edges incident with $v$, in their cyclic order around $v$ in $T$.
For each edge $uv$ of $T$, join the cycles corresponding to $u$
and $v$ along their edges labelled $uv$, so that the cycles
have one edge in common and lie on opposite sides of it.
Repeating this operation for all edges of $T$ gives a cubic
outerplane graph $G_T$.

\begin{figure}[H]
    \centering
\begin{tikzpicture}[
    line width=0.7pt,
    vertex/.style={
        circle,
        fill=black,
        inner sep=1.5pt
    },
    mylabel/.style={
        font=\small
    },
    number/.style={
        font=\small
    }
]


\node[vertex] (v1) at (2.1,2.0) {};
\node[vertex] (v2) at (1.05,3.0) {};
\node[vertex] (v3) at (3.15,3.0) {};
\node[vertex] (v4) at (2.1,0.85) {};

\draw (v1)--(v2);
\draw (v1)--(v3);
\draw (v1)--(v4);

\node[number] at (0.95,3.25) {2};
\node[number] at (3.25,3.25) {3};
\node[number] at (1.85,1.82) {1};
\node[number] at (2.1,0.55) {4};


\draw[-latex,line width=0.7pt] (3.65,2)--(4.35,2);


\node[vertex] (a) at (5.5,2) {};
\node[vertex] (b) at (6.1,3) {};
\node[vertex] (c) at (7.3,3) {};
\node[vertex] (d) at (7.85,2) {};
\node[vertex] (e) at (7.3,1) {};
\node[vertex] (f) at (6.1,1) {};

\draw[line width=1.5pt] (a)--(b);
\draw[line width=1.5pt] (c)--(d);
\draw[line width=1.5pt] (e)--(f);

\draw(b)--(c);\draw(d)--(e);\draw(f)--(a);

\node[vertex] (g) at (5.6,3.55) {};
\node[vertex] (h) at (5.0,2.55) {};

\draw[line width=1.5pt] (g)--(h);

\draw (g)
    .. controls (4.65,3.65) and (4.5,3) .. (h);

\node[vertex] (i) at (7.75,3.55) {};
\node[vertex] (j) at (8.3,2.55) {};

\draw[line width=1.5pt] (i)--(j);

\draw (i)
    .. controls (8.7,3.65) and (8.9,3) .. (j);

\node[vertex] (k) at (6.1,0.45) {};
\node[vertex] (l) at (7.3,0.45) {};

\draw[line width=1.5pt] (k)--(l);

\draw (k)
    .. controls (6.4,-0.25) and (7.0,-0.25) .. (l);

\node[mylabel] at (6.7,2.05) {1};
\node[mylabel] at (5.0,3.2) {2};
\node[mylabel] at (8.25,3.2) {3};
\node[mylabel] at (6.7,0.15) {4};


\draw[-latex,line width=0.9pt] (8.95,2)--(9.65,2);


\node[vertex] (A) at (10.65,3) {};
\node[vertex] (B) at (11.85,3) {};
\node[vertex] (C) at (12.45,2) {};
\node[vertex] (D) at (11.85,1) {};
\node[vertex] (E) at (10.65,1) {};
\node[vertex] (F) at (10.05,2) {};

\draw (A)--(B);
\draw[line width=1.5pt] (B)--(C);
\draw (C)--(D);
\draw[line width=1.5pt] (D)--(E);
\draw (E)--(F);
\draw[line width=1.5pt] (F)--(A);

\draw (A)
    .. controls (9.8,3.15) and (9.5,2.65) .. (F);

\draw (B)
    .. controls (12.7,3.15) and (13.0,2.65) .. (C);

\draw (E)
    .. controls (10.95,0.05) and (11.55,0.05) .. (D);

\node[mylabel] at (11.25,2.05) {1};
\node[mylabel] at (10.1,2.65) {2};
\node[mylabel] at (12.4,2.65) {3};
\node[mylabel] at (11.25,0.55) {4};

\end{tikzpicture}
 \caption{The construction of $G_T$ from a plane tree $T$.}
   \label{fig:FTree}  
 \end{figure}
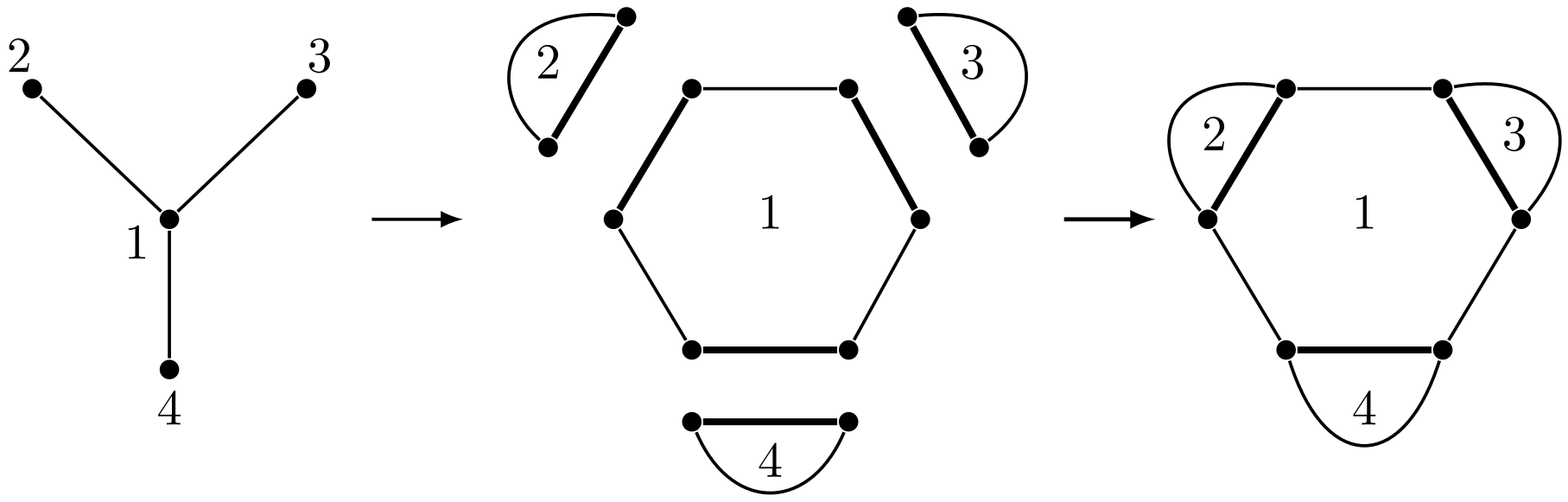

Figure~\ref{fig:FTree} illustrates the construction for the plane
tree $T=K_{1,3}$. The central vertex, labelled $1$, is replaced
by a hexagon, while the leaves $2,3,4$ are replaced by digons.
Each digon is joined to the hexagon along the facing bold edges.
The resulting graph $G_T$ has six vertices and nine edges.
Its four bounded faces correspond to the four vertices of $T$
and carry the same labels. Two bounded faces share an edge
precisely when the corresponding vertices are adjacent in $T$.
Thus the characteristic tree of $G_T$ is $T$.

Its outer boundary
is a Hamiltonian cycle, and the edges shared by the cycles form
a perfect matching. If $e(T)\ge1$, then
\[
v(G_T)=2e(T),\qquad e(G_T)=3e(T).
\]
The construction above uses the plane embedding of $T$, but the
polynomial defined below depends only on the abstract tree $T$.
 
\subsection{The subforest matching-number polynomial of a tree}
For a forest $H$, a \emph{matching} is a set of edges with pairwise
disjoint endpoints, and \emph{matching number} ${\mu}(H)$ is the largest possible size of a
matching in $H$.  For $F\subseteq E(T)$, let $T[F]=(V(T),F)$ be the
\emph{spanning subforest}, including all isolated vertices.

We define the \emph{subforest matching-number polynomial} of $T$ by
$$
Z_T(x)=\sum_{F\subseteq E(T)}x^{{\mu}(T[F])}.$$
Thus $Z_T(x)$ counts the spanning subforests of $T$ according
to their matching numbers. 

\begin{example}
Let $T=K_{1,3}$ be the tree in Figure~\ref{fig:FTree}.
The empty edge set contributes $1$. Since all three edges
have a common endpoint, each of the $2^3-1=7$ nonempty
edge subsets has matching number one and contributes $x$.
Thus
\[
Z_{K_{1,3}}(x)=1+7x.
\]

Now consider the path $P_4$ on four vertices, with consecutive
edges $e_1,e_2,e_3$. The two edge subsets $\{e_1,e_3\}$ and
$\{e_1,e_2,e_3\}$ have matching number two, while each of
the other five nonempty edge subsets has matching number one.
Together with the contribution from the empty edge set,
this gives
\[
Z_{P_4}(x)=1+5x+2x^2.
\]
\end{example}
  
The subforest matching-number polynomial is an auxiliary polynomial, rather than the genus polynomial
of $T$ itself. We show below that it is closely related to the
genus polynomial of $G_T$.

Chen and Wang's recurrence for orientable embeddings gives the
following relation. We give a proof using matchings to explain
the connection between the two polynomials.

\begin{prop}
\label{prop:tree-correspondence}
For every nontrivial plane tree $T$, the corresponding cubic
outerplane multigraph $G_T$ satisfies
$$g_{G_T}(x)=2^{e(T)}Z_T(x).$$
\end{prop}

\begin{proof}
For each nontrivial plane tree $T$, let
\[
\Phi_T(x)=2^{-e(T)}g_{G_T}(x),
\]
and set $\Phi_{\varnothing}(x)=\Phi_{K_1}(x)=1$ as formal
initial values. We prove that $\Phi_T(x)=Z_T(x)$ by showing
that the two polynomials satisfy the same recurrence and
initial conditions.

Suppose that $T$ has at least three vertices. Let $u$ be a leaf
of $T$ with neighbor $v$, and let $d=d_T(v)$. Let
$T_1,\ldots,T_{d-1}$ be the components of $T-\{u,v\}$,
as shown in Figure~\ref{fig:Treeleaf}.
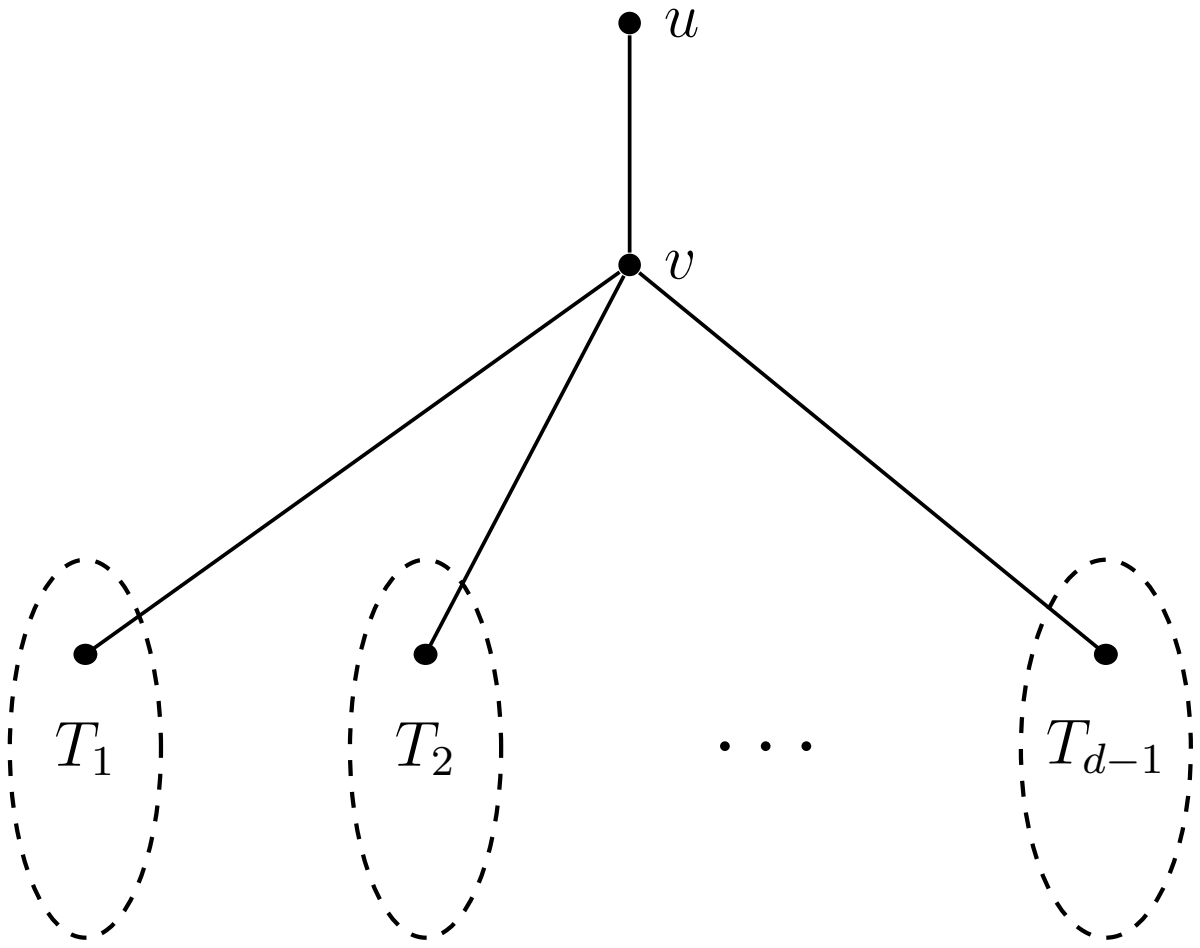
\begin{figure}[H]
    \centering
\begin{tikzpicture}[
    solidline/.style={draw=black,line width=0.7pt},
    blacknode/.style={circle, fill=black, inner sep=1.5pt},
    dashedellipse/.style={ellipse, draw, dashed, thick, minimum width=1cm, minimum height=2.5cm,inner sep=0pt},
     xscale=0.9,yscale=0.8
]
\node[blacknode, label={right: \(u\)}] (u) at (-0.5, 4.5) {};
\node[blacknode, label={right: \(v\)}] (v) at (-0.5, 2.5) {};

\draw[solidline] (u) -- (v);

\node[dashedellipse] (T1) at (-4.5, -1.5) { \(T_1\)};
\node[dashedellipse] (T2) at (-2, -1.5) { \(T_2\)};
\node[dashedellipse] (Td) at (3, -1.5) {\(T_{d-1}\)};

\coordinate (T1node) at ($ (T1.north) + (0, -0.8) $);
\coordinate (T2node) at ($ (T2.north) + (0, -0.8) $);
\coordinate (Tdnode) at ($ (Td.north) + (0, -0.8) $);

\fill (T1node) circle (2.5pt);
\fill (T2node) circle (2.5pt);
\fill (Tdnode) circle (2.5pt);

\draw[solidline] (v) -- (T1node);
\draw[solidline] (v) -- (T2node);
\draw[solidline] (v) -- (Tdnode);

\node at (0.5, -1.5) {\Large \(\cdots\)};
\end{tikzpicture}
   \caption{The tree $T$ and the components of $T-\{u,v\}$.}
   \label{fig:Treeleaf}
\end{figure}

By Chen and Wang~\cite[Theorems~2.7 and~2.9]{ChenWang2017},
\begin{equation}\label{eq:chen-wang-leaf}
\Phi_T(x)=\Phi_{T-u}(x)
 +2^{d-1}x\prod_{i=1}^{d-1}\Phi_{T_i}(x),
\end{equation}
with $\Phi_{K_2}(x)=1+x$. Here we have replaced each even
power $z^{2j}$ in their orientable recurrence by $x^j$
and used the normalization above.

We now derive the same recurrence for $Z_T(x)$. Divide the
edge subsets $F\subseteq E(T)$ into two cases.

If $uv\notin F$, then $u$ is isolated in $T[F]$. Deleting
$u$ does not change the matching number, so these subsets
contribute $Z_{T-u}(x)$.

If $uv\in F$, then some maximum matching of $T[F]$ contains
$uv$. To see this, suppose that a maximum matching $M$ does
not contain $uv$. Since $u$ is a leaf, it is unmatched in $M$.
The vertex $v$ must be matched, since otherwise adding $uv$
would give a larger matching. Replacing the edge of $M$
incident with $v$ by $uv$ therefore gives a maximum matching
containing $uv$.

Let $F_i=F\cap E(T_i)$. A matching containing $uv$ cannot
use any other edge incident with $v$, and its remaining
edges lie in the forests $T_i[F_i]$. Conversely, $uv$
together with a maximum matching from each $T_i[F_i]$
forms a matching in $T[F]$. Hence
\[
\mu(T[F])=1+\sum_{i=1}^{d-1}\mu(T_i[F_i]).
\]
For fixed $F_1,\ldots,F_{d-1}$, this value does not depend
on which of the other $d-1$ edges incident with $v$ belong
to $F$. These edges can be chosen independently, giving
$2^{d-1}$ distinct edge subsets. Summing over all choices
therefore gives
$$Z_T(x)=Z_{T-u}(x)
 +2^{d-1}x\prod_{i=1}^{d-1}Z_{T_i}(x).$$

Finally,
\[
Z_{\varnothing}(x)=Z_{K_1}(x)=1,
\qquad Z_{K_2}(x)=1+x.
\]
Thus $\Phi_T$ and $Z_T$ have the same initial values and
satisfy the same recurrence. Induction on $|V(T)|$ gives
$\Phi_T(x)=Z_T(x)$, Proposition \ref{prop:tree-correspondence} follows.
\end{proof}

We will use this construction again in the proof of
Theorem~\ref{thm:full-density}. Since $T$
has $2^{e(T)}$ edge subsets, we have $Z_T(1)=2^{e(T)}$ and hence
$g_{G_T}(1)=2^{2e(T)}$. This agrees with
\eqref{eq:rotation-total}, since $G_T$ is cubic and has
$2e(T)$ vertices.

\begin{example}
Let $T$ be the tree shown on the right in Figure \ref{fig:Tree}.
It has two adjacent vertices of degree three, each joined
to two leaves. Thus $e(T)=5$ and $\mu(T)=2$.

The empty edge set has matching number zero. A nonempty
edge subset has matching number one precisely when all
its edges are incident with one of the two non-leaf vertices.
There are
\[
(2^3-1)+(2^3-1)-1=13
\]
such subsets; the subset consisting only of the edge joining
the two non-leaf vertices is counted twice and is therefore
subtracted once. The remaining $2^5-1-13=18$ subsets have
matching number two. Hence
\[
Z_T(x)=1+13x+18x^2.
\]
By Proposition~\ref{prop:tree-correspondence},
\[
g_{G_T}(x)
=2^5Z_T(x)
=32+416x+576x^2.
\]

For $K_{1,3}$ and $P_4$ each have three edges,
Proposition~\ref{prop:tree-correspondence} gives
\[
\begin{aligned}
g_{G_{K_{1,3}}}(x)
&=2^3Z_{K_{1,3}}(x)
=8+56x,\\
g_{G_{P_4}}(x)
&=2^3Z_{P_4}(x)
=8+40x+16x^2.
\end{aligned}
\]
\end{example}

We split $Z_T(x)$ into two sums according to whether some
maximum matching does not cover the root. Each edge subset
is counted once, with its matching number recorded by the
exponent of $x$.

Let $(T,v)$ be a rooted tree. Deleting $v$ cannot increase
the matching number and decreases it by at most one. Thus,
for $F\subseteq E(T)$, let
\[
\delta_v(F)=\mu(T[F])-\mu(T[F]-v)\in\{0,1\}.
\]
Define
\begin{equation*}
\begin{aligned}
A_T(x)&=\sum_{\substack{F\subseteq E(T)\\\delta_v(F)=0}}
                 x^{\mu(T[F])},\\
B_T(x)&=\sum_{\substack{F\subseteq E(T)\\\delta_v(F)=1}}
                 x^{\mu(T[F])}.
\end{aligned}
\end{equation*}
Then $Z_T(x)=A_T(x)+B_T(x)$. An edge subset contributes
to $A_T(x)$ precisely when some maximum matching of $T[F]$
does not cover $v$; it contributes to $B_T(x)$ precisely
when every maximum matching covers $v$.

\begin{example}
Let $T$ be the three-vertex path with edges $vu,uw$ and
root $v$. The edge subsets $\varnothing$, $\{uw\}$, and
$\{vu,uw\}$ contribute $1,x,x$, respectively, to $A_T(x)$,
while $\{vu\}$ contributes $x$ to $B_T(x)$. Hence
$A_T(x)=1+2x, B_T(x)=x.$
\end{example}

\begin{lemma}
\label{lem:root-states}
Let $T_1,\ldots,T_d$ be the child subtrees of $(T,v)$. Then
\begin{equation}\label{eq:root-state-recursions}
\begin{aligned}
A_T(x)&=\prod_{i=1}^d
          \bigl(A_{T_i}(x)+2B_{T_i}(x)\bigr),\\
B_T(x)&=x\left[
          2^d\prod_{i=1}^d
          \bigl(A_{T_i}(x)+B_{T_i}(x)\bigr)-A_T(x)
          \right].
\end{aligned}
\end{equation}
For the single-vertex tree, $A_T(x)=1$ and $B_T(x)=0$.
\end{lemma}

\begin{proof}
Let $v_i$ be the root of $T_i$. Fix edge subsets
$F_i\subseteq E(T_i)$, and let
\[
H_i=T_i[F_i],\qquad
\delta_i=\mu(H_i)-\mu(H_i-v_i),\qquad
s=\sum_{i=1}^d\mu(H_i).
\]
An edge subset $F\subseteq E(T)$ is determined uniquely
by these $F_i$ and the set
\[
I=\{i:vv_i\in F\}.
\]

The largest matching that does not cover $v$ has $s$ edges.
Among the matchings containing $vv_i$ for some $i\in I$,
the largest size is
\[
1+\mu(H_i-v_i)+\sum_{k\ne i}\mu(H_k)
=s+1-\delta_i.
\]
Indeed, after choosing $vv_i$, the remaining matching edges
can be chosen independently in $H_i-v_i$ and the other
child forests. Since a matching uses at most one edge
incident with $v$, we obtain
\begin{equation}\label{eq:root-matching-increment}
\mu(T[F])
=s+\max\bigl(\{0\}\cup\{1-\delta_i:i\in I\}\bigr).
\end{equation}
Also, $\mu(T[F]-v)=s$. Thus $F$ contributes to $B_T(x)$
precisely when some $i\in I$ has $\delta_i=0$;
otherwise it contributes to $A_T(x)$.

To compute $A_T(x)$, every edge $vv_i$ with $\delta_i=0$
must not be chosen, while each edge with $\delta_i=1$
may be chosen or not. The $i$th child therefore contributes
$A_{T_i}(x)+2B_{T_i}(x)$. In all these cases,
$\mu(T[F])=s$, so multiplying the child contributions
gives the first recurrence.

For the second recurrence, first assign the weight $x^s$
to every edge subset $F$. Each of the $d$ edges incident
with $v$ may be chosen or not, so the sum of these
weights is
\[
2^d\prod_{i=1}^d
\bigl(A_{T_i}(x)+B_{T_i}(x)\bigr).
\]
The subsets contributing to $A_T(x)$ already have their
correct weights. Subtracting $A_T(x)$ leaves exactly the
subsets contributing to $B_T(x)$, each still with weight
$x^s$. By~\eqref{eq:root-matching-increment}, their matching
number is $s+1$. Multiplying by $x$ gives the second
recurrence.

For a single vertex, the only edge subset is empty,
giving $A_T(x)=1$ and $B_T(x)=0$.
\end{proof}

\begin{example}
Let $T$ be the four-vertex path with edges $vu,uw,wz$
and root $v$. Its only child subtree $T_1$ is the
three-vertex path rooted at $u$, for which
$A_{T_1}(x)=1+2x,B_{T_1}(x)=x.$ The recurrences give
\[
\begin{aligned}
A_T(x)
&=A_{T_1}(x)+2B_{T_1}(x)
=1+4x,\\
B_T(x)
&=x\left[2\bigl(A_{T_1}(x)+B_{T_1}(x)\bigr)-A_T(x)\right]\\
&=x\left[2(1+3x)-(1+4x)\right]
=x+2x^2.
\end{aligned}
\]
Here the edge subsets contributing to $B_T(x)$ are
$\{vu\}$, $\{vu,wz\}$, and $\{vu,uw,wz\}$, with matching
numbers $1,2,2$, respectively. Thus
$Z_T(x)=A_T(x)+B_T(x)=1+5x+2x^2.$
\end{example}

\begin{example}
Let $T=K_{1,3}$ be rooted at its central vertex $v$.
Each of its three child subtrees consists of a single
vertex, so
$A_{T_i}(x)=1, B_{T_i}(x)=0, (i=1,2,3).$ 
The recurrences give
$$
\begin{aligned}
A_T(x)&=(1+2\cdot0)^3=1,\\
B_T(x)&=x\left[2^3(1+0)^3-1\right]=7x.
\end{aligned}
$$
Indeed, the empty edge set contributes $1$ to $A_T(x)$.
Each of the seven nonempty edge subsets has matching
number one, and every maximum matching covers $v$,
so each contributes $x$ to $B_T(x)$. In the second
recurrence, subtracting $A_T(x)=1$ removes the contribution
of the empty edge set. Hence $Z_T(x)=A_T(x)+B_T(x)=1+7x.$
\end{example}

\section{Proof of Theorem \ref{thm:stable}}

For integers $s\ge1$ and $r\ge0$, let $T_{s,r}$ be the rooted
tree whose root has $s$ children, each with $r$ leaf children.
Let $G_{T_{s,r}}$ be the associated cubic outerplanar multigraph
and let $q=2^r-1$. In this section, we prove Theorem \ref{thm:stable} by providing a cubic outerplanar graph $G_{T_{15,5}}$ whose genus polynomial has a zero with positive real part. We also establish the non-log-concavity of the genus distributions for some $G_{T_{s,r}}$.

We first give the genus polynomial of $G_{T_{s,r}}$ as follows.

\begin{prop}\label{prop:genus-Tsr}
The subforest matching-number polynomial  of $T_{s,r}$ and the genus
polynomial of $G_{T_{s,r}}$ satisfy
\[
\begin{aligned}
Z_{T_{s,r}}(x)
&=(1-x)(1+2qx)^s+2^s x(1+qx)^s,\\
g_{G_{T_{s,r}}}(x)
&=2^{s(r+1)}Z_{T_{s,r}}(x).
\end{aligned}
\]
\end{prop}

\begin{proof}
Each child subtree of the root is a star $S_r$ with $r$ leaves,
rooted at its center. The empty edge set contributes $1$ to
$A_{S_r}(x)$. Each of the $q$ nonempty edge sets has matching
number one, which drops to zero when the center is deleted.
Thus $A_{S_r}(x)=1$ and $B_{S_r}(x)=qx$. Applying the two
recurrences in~\eqref{eq:root-state-recursions} to the $s$ copies
of $S_r$ gives
\[
\begin{aligned}
A_{T_{s,r}}(x)&=(1+2qx)^s,\\
B_{T_{s,r}}(x)&=x\bigl[2^s(1+qx)^s-(1+2qx)^s\bigr].
\end{aligned}
\]
Their sum is $Z_{T_{s,r}}(x)$. Since $T_{s,r}$ has $s$ edges
from the root to its children and $sr$ edges from the children
to the leaves, $e(T_{s,r})=s(r+1)$. The genus polynomial
formula follows from Proposition~\ref{prop:tree-correspondence}.
\end{proof}

\subsection{Not stable}
We now show that the genus polynomial of $G_{T_{s,r}}$
fails to be stable for certain choices of $s$ and $r$.

\begin{proof}[\bf{Proof of Theorem~\ref{thm:stable}}]
Take $s=15$ and $r=5$. By Proposition~\ref{prop:genus-Tsr},
\[
Z_{T_{15,5}}(x)
=(1-x)(1+62x)^{15}+2^{15}x(1+31x)^{15}.
\]
Set
\[
Q(y)=62Z_{T_{15,5}}(y/62)
=(62-y)(1+y)^{15}+y(2+y)^{15}.
\]
Differentiating and evaluating at $y=2i$ gives
\[
Q(2i)=1376242+126746i,\qquad
Q'(2i)=-3390715+13231068i.
\]
In particular, $Q(2i)\ne0$ and
\[
\operatorname{Re}\frac{Q'(2i)}{Q(2i)}
=\frac{-3390715\cdot1376242+13231068\cdot126746}
       {|Q(2i)|^2}
=\frac{-2989459448302}{|Q(2i)|^2}<0.
\]

Because $Q(y)$ is a polynomial of degree 15, we let $\rho_1,\ldots,\rho_{15}$ be the zeros of $Q(y)$, counted with
multiplicity. Differentiating the factorization of $Q(y)$
and dividing by $Q(y)$ yields
\[
\frac{Q'(2i)}{Q(2i)} = \sum_{j=1}^{15} \frac{1}{2i - \rho_j}.
\]
Consequently, 
\[
\operatorname{Re} \frac{Q'(2i)}{Q(2i)} = \sum_{j=1}^{15} \operatorname{Re} \frac{1}{2i - \rho_j}=\sum_{j=1}^{15}\frac{-\operatorname{Re}\rho_j}{|2i-\rho_j|^2}.
\]
Since this sum is negative, at least one zero $\rho_j$ has
positive real part. 

On the other hand, for every real $y>0$,
\[
Q(y)=62(1+y)^{15}
     +y\bigl[(2+y)^{15}-(1+y)^{15}\bigr]>0.
\]
Thus $Q(y)$ has no positive real zeros, and the zero $\rho_j$ found above must be nonreal. As $Q(y)$ has real coefficients,
$\overline{\rho_j}$ is also a zero. Hence $Q(y)$ has a pair of nonreal conjugate zeros in the open right half-plane. 

The change of variable
$y=62x$ gives a pair of nonreal conjugate zeros of
$Z_{T_{15,5}}(x)$ with positive real part.
Since $T_{15,5}$ has $90$ edges,
Proposition~\ref{prop:genus-Tsr} gives
$g_{G_{T_{15,5}}}(x)=2^{90}Z_{T_{15,5}}(x)$. The result follows.

By subdividing the multiple edges of the multigraph $G_{T_{15,5}}$, we obtain a simple outerplanar graph of maximum degree at most three, without changing its genus polynomial. The theorem follows.
\end{proof}

 \begin{rem}
A relatively elementary proof of the existence of a nonreal
zero of $Q$ can be obtained using only its three leading
coefficients. We give a sketch proof of this fact. Indeed, if all $15$ zeros of
\[
Q(y)=(62-y)(1+y)^{15}+y(2+y)^{15}
\]
were real, Vieta's formulas and the Cauchy--Schwarz inequality
would give
\[
\left(\frac{1245}{15}\right)^2
\ge 77\frac{9695}{\binom{15}{2}},
\]
where $77, 1245,$ and $9695$  are the coefficients of $y^{15}, y^{14},$ and $y^{13}$ in $Q(y)$, respectively.
However, $3\cdot83^2=20667<21329=77\cdot277$, so this inequality
fails. Thus $Q(y)$ has a nonreal zero. 

Although this approach does not determine the signs of
the real parts of the zeros, their numerical approximations
can.

For completeness, we compute all zeros of $Q(y)$ numerically
using Mathematica, as shown in Table~\ref{tab:zeros-Q}. As can be seen from the table, $Q(y)$  has two zeros on the open right half-plane and thirteen zeros in the open left half-plane. Hence $Q(y)$ is not stable.

\begin{table}[htbp]
\centering
\caption{Zeros of $Q(y)$.}
\label{tab:zeros-Q}
\begin{tabular}{ccl}
\hline
No. & Zero & Real part \\
\hline
1 & $-0.00186582$ & Negative \\
2, 3 & $-1.43651569\pm0.05230395i$ & Negative \\
4, 5 & $-1.43056665\pm0.16162122i$ & Negative \\
6, 7 & $-1.41622285\pm0.28687584i$ & Negative \\
8, 9 & $-1.38611363\pm0.44638203i$ & Negative \\
10, 11 & $-1.31754301\pm0.67880507i$ & Negative \\
12, 13 & $-1.11646268\pm1.09049528i$ & Negative \\
14, 15 & $0.01994183\pm2.06229884i$ & Positive \\
\hline
\end{tabular}
\end{table}
\end{rem}

\subsection{Non-log-concavity}
 We then show that, for suitable choices of $r$ and $s$, the graphs
$G_{T_{r,s}}$ have non-log-concave genus distributions. These graphs
provide a new class of counterexamples to Conjecture~\ref{conj:LCGD},
alongside those constructed by Mohar~\cite{Mohar2026}.

\begin{lemma}\label{lem:formula}
Let $s,r\ge1$ and let $Z_{T_{s,r}}(x)=\sum_{k=0}^s c_kx^k$.
Then $c_0=1$ and
\begin{equation}\label{eq:coefficient}
c_k=2^kq^k\binom{s}{k}
     +(2^s-2^{k-1})q^{k-1}\binom{s}{k-1}
     \qquad(1\le k\le s).
\end{equation}
In particular, $c_k>0$ for $0\le k\le s$.
\end{lemma}

\begin{proof}
In the formula for $Z_{T_{s,r}}(x)$ in
Proposition~\ref{prop:genus-Tsr}, the two terms of degree $s+1$
cancel. The binomial theorem gives $c_0=1$ and
\eqref{eq:coefficient}. Both summands in \eqref{eq:coefficient}
are positive for $1\le k\le s$.
\end{proof}

\begin{thm}\label{thm:coefficient-failure}
For every $r\ge17$, let $s=3r-2$ and $k=2r-1$. The
coefficients of $Z_{T_{s,r}}(x)$ satisfy
\[
c_k^2<c_{k-1}c_{k+1}.
\]
Consequently, the genus polynomial of $G_{T_{s,r}}$
fails log-concavity at index $k$.
\end{thm}

\begin{proof}
For $1\le i\le s$, 
By \eqref{eq:coefficient} in Lemma \ref{lem:formula}, we let
\begin{equation}\label{eq:d-definition}
d_i=2q\binom{s}{i}+(2^{s-i+1}-1)\binom{s}{i-1}.
\end{equation} Then 
\begin{equation}\label{eq:rescale}
c_i=(2q)^{i-1}d_i.
\end{equation}
Since $2\le k\le s-1$, the differences
$c_{k-1}c_{k+1}-c_k^2$ and $d_{k-1}d_{k+1}-d_k^2$
have the same sign.

Let $C=\binom{s}{k}$. Using $s-k+1=r$ in
\eqref{eq:d-definition} gives
\begin{align*}
\frac{d_{k-1}}{C}
&=\frac{2(2r-1)\bigl(q(3r-1)+r-1\bigr)}{r(r+1)},
\\
\frac{d_k}{C}
&=\frac{q(4r-1)}{r},
\\
\frac{d_{k+1}}{C}
&=\frac{q(3r-2)-r}{2r}.
\end{align*}
It follows that
\begin{equation}\label{eq:curvature}
\frac{d_{k-1}d_{k+1}-d_k^2}{C^2}
=\frac{E_r}{r^2(r+1)},
\end{equation}
where
$$E_r=(2r^3-35r^2+20r-3)q^2
    -2(2r-1)^2q-r(r-1)(2r-1).$$

The coefficient of $q^2$ is $48$ at $r=17$. For $r\ge18$,
it is $r^2(2r-35)+20r-3\ge r$. Also,
$q=2^r-1\ge r+\binom{r}{2}\ge9r$ for $r\ge17$. Hence
\[
E_r\ge rq(q-8r)-2r^3\ge7r^3>0.
\]
Equations \eqref{eq:rescale} and \eqref{eq:curvature} now give
$c_k^2<c_{k-1}c_{k+1}$. By Proposition~\ref{prop:genus-Tsr},
the genus coefficients are obtained by multiplying the $c_i$
by $2^{s(r+1)}$, so the same strict inequality holds for them.
\end{proof}
\begin{rem}
The counterexamples to Conjecture~\ref{conj:LCGD} presented
here are $2$-connected, whereas those constructed by
Mohar~\cite{Mohar2026} are $4$-connected. 

Our results provide further evidence that the failure of
log-concavity is not confined to highly connected graphs
or exceptional graph constructions. In particular, we
exhibit an infinite family of simple $2$-connected
outerplanar graphs of maximum degree at most three whose
genus distributions are not log-concave. This shows that
non-log-concavity can occur even under strong structural
restrictions on the underlying graphs.
\end{rem}

\section{Proof of Theorem~\ref{thm:full-density}}
In this section, we prove Theorem \ref{thm:full-density}, which establishes that the zeros of genus polynomials are dense in the complex plane. The proof relies on two auxiliary lemmas and the construction of suitable rooted trees.

Let $$D_T(x)=A_T(x)+2B_T(x),~~R_T(x)=\frac{B_T(x)}{A_T(x)},~~\mbox{and}~~W_T(x)=\frac{2Z_T(x)}{D_T(x)}.$$
Only the empty edge set has matching number zero, and it
contributes to $A_T(x)$. Hence
$A_T(0)=1, B_T(0)=0, D_T(0)=1.$ In particular, the denominators defining $R_T(x)$ and
$W_T(x)$ are nonzero polynomials. 

Since
$Z_T(x)=A_T(x)+B_T(x)$, the definitions above give
$$
W_T(x)=\varphi(R_T(x)), ~\mbox{where}~ \varphi(r)=\frac{2(1+r)}{1+2r}.$$
Moreover, by Lemma \ref{lem:root-states}
\[
A_T(x)=\prod_{i=1}^dD_{T_i}(x),
\]
so the second recurrence in~\eqref{eq:root-state-recursions}
gives
\begin{equation}\label{eq:density-message}
\begin{aligned}
R_T(x)
&=x\left[
\frac{2^d\prod_{i=1}^d Z_{T_i}(x)}
     {\prod_{i=1}^d D_{T_i}(x)}-1
\right]\\
&=x\left[\prod_{i=1}^dW_{T_i}(x)-1\right].
\end{aligned}
\end{equation}
In particular,
\[
R_T(0)=0,\qquad W_T(0)=2.
\]
These identities hold as rational functions and may be
evaluated at any complex point where the 
denominators are nonzero.

\begin{lemma}\label{lem:contractive}
For every $\lambda\in\mathbb C\setminus\mathbb R$, there is a
finite rooted tree $T$ of height two such that
\[
 D_T(\lambda)\ne0,
 \qquad 0<|W_T(\lambda)|<1.
\]
Moreover $W_T$ is nonconstant.
\end{lemma}
\begin{proof}
Recall that $W_T(x)=\varphi(R_T(x))$, where
$\varphi(r)=\frac{2(1+r)}{1+2r}.$ 
For $r\ne-1/2$,
$$|\varphi(r)|<1
~\Longleftrightarrow~4|1+r|^2<|1+2r|^2~\Longleftrightarrow~
\operatorname{Re}r<-\frac34.$$
Moreover, $\varphi(r)=0$ only at $r=-1$. For each $\lambda\in\mathbb C\setminus\mathbb R$, we therefore seek a tree
$T$ for which $D_T(\lambda)\ne0$ and $R_T(\lambda)$ lies
to the left of the line $\operatorname{Re}r=-3/4$ and differs
from $-1$.

Let $S_m$ be the star with $m$ leaves, rooted at its centre.
Every nonempty edge subset of $S_m$ has matching number one, and
every maximum matching covers the centre.  So we have 
$$A_{S_m}(x)=1,~
B_{S_m}(x)=(2^m-1)x, $$and
\begin{equation}\label{eqSm}
W_{S_m}(x)=1+\frac{1}{1+2(2^m-1)x}.\end{equation}
In particular, $W_{S_m}(\lambda)\to 1$ as $m\to\infty$. 
 
For $K>0$, and each integer $m\ge 1$, let $N_m=\lceil (2^{m+1}-2)K\rceil$, then
$N_m/(2^{m+1}-2)\to K$ as $m\to\infty$. By~\eqref{eqSm} and the preceding limit, we have 
\[
N_m\bigl(W_{S_m}(\lambda)-1\bigr)
=
\frac{N_m/(2^{m+1}-2)}{\lambda+1/(2^{m+1}-2)}
\longrightarrow \frac{K}{\lambda} ~~\mbox{as}~~ m\to\infty.
\]

Since $W_{S_m}(\lambda)\to1$ as $m\to\infty$, using the analytic branch of the logarithm near \(1\) with \(\log1=0\), we have
\[
\frac{\log W_{S_m}(\lambda)}
{W_{S_m}(\lambda)-1}\longrightarrow1, ~~\mbox{as}~ m\to\infty.
\]
Consequently, as $m\to\infty$,
\[
N_m\log W_{S_m}(\lambda)
\longrightarrow\frac{K}{\lambda},
\]
and 
\begin{equation}\label{eq:star-log-limit}
W_{S_m}(\lambda)^{N_m}
=\exp\left(N_m\log W_{S_m}(\lambda)\right)
\longrightarrow e^{K/\lambda}.
\end{equation}

One can compute that the argument of $\lambda e^{K/\lambda}$ is
\[
\arg\lambda+K\operatorname{Im}(1/\lambda)
\pmod{2\pi}.
\]
Since \(\lambda\notin\mathbb R\), we have
\(\operatorname{Im}(1/\lambda)\ne0\). Thus, by choosing \(K>0\)
appropriately, we can make
\[
\arg\lambda+K\operatorname{Im}(1/\lambda)
\equiv\pi\pmod{2\pi}.
\]
Consequently, 
\[
\lambda e^{K/\lambda}=-c,
\] for some $c>0$.

With this $K$ fixed, by~\eqref{eq:star-log-limit}, we have
\[
\lambda W_{S_m}(\lambda)^{N_m}
\longrightarrow -c,
 ~~\mbox{as}~ m\to\infty.
\]
We can also choose an integer $n\ge0$ such that
\[
r^*:=\lambda\bigl[2^ne^{K/\lambda}-1\bigr]
   =-2^nc-\lambda
\]
has real part less than $-3/4$. We also note that
$\operatorname{Im}r^*=-\operatorname{Im}\lambda\ne0$,
so $r^*\ne-1$.
 
Now, we construct a finite rooted tree $T_m$ of height two by joining a new root to $n$ leaves and
to the centre of each of $N_m$ disjoint copies of $S_m$,
as shown in Figure~\ref{fig:Tm}.

\begin{figure}[H]
    \centering
\begin{tikzpicture}[
    solidline/.style={draw=black, line width=0.7pt},
    blacknode/.style={circle, fill=black, inner sep=1.5pt},
    brace/.style={decorate, decoration={brace, amplitude=5pt, mirror}, thick}
]

\def\LevelOne{0}
\def\LevelTwo{-1.5}
\def\LevelThree{-3}

\node[blacknode, label={above:root}] (root) at (-0.5, \LevelOne) {};

\coordinate (nL1) at (-6.5, \LevelTwo);
\coordinate (nL2) at (-5.5, \LevelTwo);
\coordinate (nL3) at (-4.0, \LevelTwo);

\draw[solidline] (root) -- (nL1);
\draw[solidline] (root) -- (nL2);
\draw[solidline] (root) -- (nL3);

\fill (nL1) circle (2pt);
\fill (nL2) circle (2pt);
\fill (nL3) circle (2pt);

\node at (-4.75, \LevelTwo) {\(\cdots\)};

\draw[brace] (-6.6, \LevelTwo-0.4) -- (-3.8, \LevelTwo-0.4) node[midway, below=4pt] {\(n\) leaves};

\coordinate (Sm1) at (-2.0, \LevelTwo);
\coordinate (Sm2) at (0.5, \LevelTwo);
\coordinate (SmLast) at (4, \LevelTwo);

\draw[solidline] (root) -- (Sm1);
\draw[solidline] (root) -- (Sm2);
\draw[solidline] (root) -- (SmLast);

\fill (Sm1) circle (2pt); \node[right=1pt] at (Sm1) {}; 
\fill (Sm2) circle (2pt); \node[right=1pt] at (Sm2) {}; 
\fill (SmLast) circle (2pt); \node[right=1pt] at (SmLast) {}; 

\node at (2, \LevelTwo) {\(\cdots\)};

\newcommand{\drawSmLeaves}[1]{
    \coordinate (L_Left) at ($(#1) + (-0.6, \LevelThree - \LevelTwo)$);
    \coordinate (L_Mid)  at ($(#1) + (0.0, \LevelThree - \LevelTwo)$);
    \coordinate (L_Right) at ($(#1) + (1, \LevelThree - \LevelTwo)$);
    
    \draw[solidline] (#1) -- (L_Left);
    \draw[solidline] (#1) -- (L_Mid);
    \draw[solidline] (#1) -- (L_Right);
    
    \fill (L_Left) circle (2pt);
    \fill (L_Mid) circle (2pt);
    \fill (L_Right) circle (2pt);
    
    \node at ($(#1) + (0.4, \LevelThree - \LevelTwo)$) {\(\cdots\)};
}

\drawSmLeaves{Sm1}
\drawSmLeaves{Sm2}
\drawSmLeaves{SmLast}

\draw[brace] ($(Sm1) + (-0.8, \LevelThree--1)$) -- ($(Sm1) + (1, \LevelThree--1)$) node[midway, below=4pt] {\(m\) leaves};

\draw[brace] (-3, \LevelThree-1.5) -- (5.5, \LevelThree-1.5) node[midway, below=4pt] {\(N_m\) copies of \(S_m\)};

\end{tikzpicture}
    \caption{The rooted tree $T_m$.}
    \label{fig:Tm}
\end{figure}
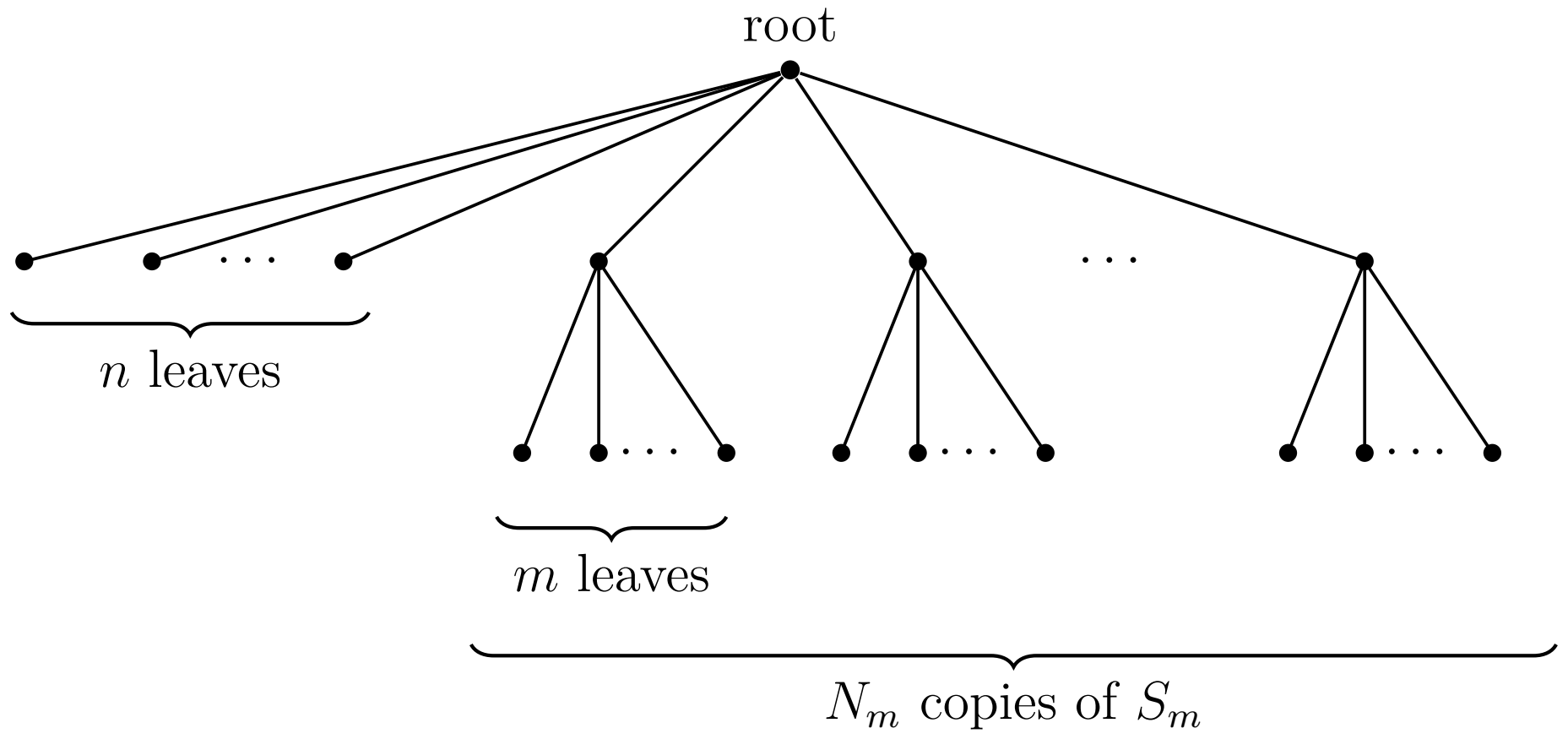

For the single-vertex tree $S_0$, we have 
$$A_{S_0}(x)=1,~B_{S_0}(x)=0,~\mbox{and}~W_{S_0}(x)=2.$$
Combining this with \eqref{eqSm} 
and \eqref{eq:density-message}, we have
\[
R_{T_m}(x)=x\bigl(2^nW_{S_m}(x)^{N_m}-1\bigr).
\]
It follows from~\eqref{eq:star-log-limit} that, as $m\to\infty$,
\[
R_{T_m}(\lambda)
\longrightarrow
\lambda(2^ne^{K/\lambda}-1)=r^*.
\]
By the discussion above, for all sufficiently large \(m\), we have
\[
\operatorname{Re}R_{T_m}(\lambda)<-\frac34,
\qquad R_{T_m}(\lambda)\ne-1.
\]
In particular, \(R_{T_m}(\lambda)\ne-1/2\), and therefore
\[
0<|W_{T_m}(\lambda)|
=|\varphi(R_{T_m}(\lambda))|<1.
\]

We next verify that \(D_{T_m}(\lambda)\ne0\). From Lemma \ref{lem:root-states}, one can compute that
\[
A_{T_m}(\lambda)
=(1+2q_m\lambda)^{N_m}.
\]
Since \(\lambda\) is nonreal, $A_{T_m}(\lambda)\ne0$. Moreover,
\[
D_{T_m}(\lambda)
=A_{T_m}(\lambda)(1+2R_{T_m}(\lambda))\ne0,
\]
because \(R_{T_m}(\lambda)\ne-1/2\).
Finally, since \(W_{T_m}(0)=2\), the function \(W_{T_m}\) is nonconstant. 

Fix one sufficiently large \(m\) and set \(T=T_m\). Then \(T\) is precisely the tree that satisfies the requirements of the lemma. This completes the proof.
\end{proof}

\begin{construction}\label{construct}
Fix $\lambda\in\mathbb C\setminus\mathbb R$, and choose a finite
rooted tree $T$ of height two as in Lemma~\ref{lem:contractive}, so that
$D_T(\lambda)\ne0,$ $0<|W_T(\lambda)|<1,$
and $W_T$ is nonconstant. For integers $j\ge1$ and $n_j\ge0$,
take $j$ disjoint copies of $T$ and $n_j$ additional vertices.
Join a new root to the root of each copy of $T$ and to each
additional vertex. Denote the resulting rooted tree by $H_j$.
\end{construction}

\begin{lemma}\label{lem:replication}
For every $\lambda \in\mathbb C\setminus\mathbb R$, $\lambda$ is an accumulation point of zeros of the
polynomials $Z_H$, where $H$ ranges over all finite trees as constructed in the Construction \ref{construct}.
\end{lemma}

\begin{proof}
Let $T$ and $H_j$ be trees defined in Construction \ref{construct}, these trees exist by Lemma \ref{lem:contractive}. Combining Lemma~\ref{lem:root-states} with $D_T(x)=A_T(x)+2B_T(x)$, $Z_T(x)=A_T(x)+B_T(x)$, $W_T(x)=2Z_T(x)/D_T(x)$,  one can compute that 
\[A_{H_j}(x)=D_T(x)^j,~~
B_{H_j}(x)=x\bigl(2^{j+n_j}Z_T(x)^j-D_T(x)^j\bigr),
\]
and
\begin{equation}\label{eq:density-replication}
Z_{H_j}(x)=D_T(x)^j
\bigl(1-x+x\,2^{n_j}W_T(x)^j\bigr).
\end{equation}

Choose an open disk $U$ centred at $\lambda$ that avoids
$0$ and $1$ and on which $D_T(x)$ and $W_T(x)$ are analytic
and nonzero. For $x\in U$, equation~\eqref{eq:density-replication}
shows that $Z_{H_j}(x)=0$ if and only if
\begin{equation}\label{eq:23}
2^{n_j}W_T(x)^j=1-\frac1x.
\end{equation}
We set $$L(x):=\log W_T(x)~~\mbox{and}~~ M(x):=\log(1-\frac1x)$$ on $U$. Thus the equation ~\eqref{eq:23}
is equivalent to
\begin{equation}\label{eq:equivalent}
2^{n_{j}}\mathrm{e}^{jL(x)}=\mathrm{e}^{M(x)} ~\iff~ jL(x)+n_j\log 2-M(x)\in 2\pi i\mathbb Z.
\end{equation}

Let $L_0=L(\lambda)$ and $M_0=M(\lambda)$. Since
\[
\operatorname{Re}L_0=\log|W_T(\lambda)|<0,
\]
 as
$j\to \infty$, we have
\[
\operatorname{Re}(jL_0-M_0) \to-\infty.\]
We take
\[
n_j=\left\lceil
\frac{\operatorname{Re}M_0-j\operatorname{Re}L_0}{\log 2}
\right\rceil+1.
\]
It is easy to see that $n_j\to +\infty$, as $j\to \infty$. And one can compute that 
$$\log2\leq j\operatorname{Re}L_0+n_j\log2-\operatorname{Re}M_0<2\log 2,$$that is 
\begin{equation}\label{eq:realpart}
\log2\leq \operatorname{Re}(jL_0+n_j\log 2-M_0)<2\log 2.
\end{equation}
Combining this with \eqref{eq:equivalent}, we have 
\[
2^{n_j}W_T(\lambda)^j\ne 1-\frac1\lambda,
\]
which implies that
\[
Z_{H_j}(\lambda)\ne0.
\]

Let $k_j$ be an integer nearest to
\[
\frac{j\operatorname{Im}L_0-\operatorname{Im}M_0}{2\pi},
\]
and define
\[
F_j(x):=jL(x)+n_j\log 2-M(x)-2\pi i k_j,
\qquad c_j:=F_j(\lambda).
\]
From \eqref{eq:realpart}, we have \begin{equation}\label{eq:realbound}
\log 2\le \operatorname{Re}c_j<2\log 2.\end{equation}
For the imaginary part of $c_j$, we have $\operatorname{Im}c_j=j\operatorname{Im}L_0-\operatorname{Im}M_0-2\pi k_j$ and 
$$\left|\frac{j\operatorname{Im}L_0-\operatorname{Im}M_0}{2\pi}-k_j\right|\leq \frac{1}{2}.$$
Then 
 \begin{equation}\label{eq:imbound}
|\operatorname{Im}c_j|\le\pi\end{equation} follows.

We now show that $F_j(x)$ has a zero close to $\lambda$.
Since $W_T(x)$ is a nonconstant rational function, $L(x)$ is nonconstant on $U$. Hence, for some integer \(\kappa\ge1\) and some \(c\ne0\), its Taylor expansion at \(\lambda\) has the form
\[
L(\lambda+w)=L_0+cw^\kappa+O(|w|^{\kappa+1}).
\]
Also, by analyticity,
\[
M(\lambda+w)=M_0+O(|w|).
\]
Substituting these expansions into $F_j(x)$ yields
\[
F_j(\lambda+w)
=c_j+jcw^\kappa+O(j|w|^{\kappa+1})+O(|w|),
\]
where the constants in the error terms are independent of \(j\).

From \eqref{eq:realbound} and \eqref{eq:imbound}, the constants $c_j$ are bounded. We set
$w=u j^{-1/\kappa}$, then $jw^\kappa=u^\kappa$, and
\[
j|w|^{\kappa+1}=|u|^{\kappa+1}j^{-1/\kappa},
\qquad
|w|=|u|j^{-1/\kappa}.
\]
Consequently, uniformly on every fixed disk $|u|\le r$,
\[
F_j(\lambda+u j^{-1/\kappa})
=c_j+cu^\kappa+O(j^{-1/\kappa}).
\] 
For sufficiently large $j$, the 
disk $|u|\le r$ is mapped into $U$ by
$u\mapsto\lambda+u j^{-1/\kappa}$.

Choose $r>0$ such that $|c|r^\kappa>C+1$. On $|u|=r$,
for all sufficiently large $j$, the uniform error is less
than $1$. Thus
\[
\left|F_j(\lambda+u j^{-1/\kappa})-cu^\kappa\right|
<C+1<|c|r^\kappa=|cu^\kappa|.
\]
By Rouch\'e's theorem~\cite{SteinShakarchi2003}, $F_j(\lambda+u j^{-1/\kappa})$ and
$cu^\kappa$ have the same number of zeros in $|u|<r$,
counted with multiplicity. Since $cu^\kappa$ has $\kappa$
zeros there, we may choose a zero $u_j$ of the first function
and set $x_j=\lambda+u_j j^{-1/\kappa}$. Then \(F_j(x_j)=0\).

Exponentiating $F_j(x_j)=0$ and using $e^{2\pi i k_j}=1$
gives
\[
2^{n_j}W_T(x_j)^j=1-\frac1{x_j}.
\]
By~\eqref{eq:density-replication}, $Z_{H_j}(x_j)=0$.
Since $Z_{H_j}(\lambda)\ne0$ and $|u_j|<r$, we have
\[
0<|x_j-\lambda|<rj^{-1/\kappa}\longrightarrow 0, ~~\mbox{as}~j\to \infty. 
\]
Consequently, \(\lambda\) is an accumulation point of the zeros of \(Z_H(x)\), where \(H\) ranges over all finite rooted trees $H_j$. The proof is complete.
\end{proof}

\begin{thm}\label{thm:T-density}
The set
\[
\bigcup_{\substack{T\text{ a finite rooted tree}\\
                   \operatorname{height}(T)\le 3}}
\{\zeta\in\mathbb C:Z_T(\zeta)=0\}
\]
is dense in $\mathbb C$.
\end{thm}

\begin{proof}
Let $\Omega$ be a nonempty open subset of $\mathbb C$. Since
$\Omega$ is open, it contains a nonreal point $\lambda$. By
Lemma~\ref{lem:replication}, there are rooted trees
$H_j$ and zeros $x_j$ of $Z_{H_j}(x)$ such that
$x_j\to\lambda$, in which each $H_j$ is defined in Construction \ref{construct}. From Construction \ref{construct}, it is easy to see that each $H_j$ has height
at most three. Since $\lambda\in\Omega$ and $\Omega$ is open,
$x_j\in\Omega$ for all sufficiently large $j$. As $\Omega$ was
arbitrary, the union of these zero sets is dense in $\mathbb C$. 
\end{proof}

\begin{proof}[\bf{Proof of Theorem~\ref{thm:full-density}}]
By Proposition~\ref{prop:tree-correspondence}, $g_{G_{H_j}}(x)=2^{e(H_j)}Z_{H_j}(x) $. Combining this with Theorem \ref{thm:T-density}, the zeros of the
genus polynomials of cubic outerplanar multigraphs
whose characteristic trees can be rooted with height at most
three form a dense subset of $\mathbb C$. The set
$\mathcal Z_{\mathcal C}$ is also dense in $\mathbb C$. By subdividing the multiple edges of the multigraph, we obtain a simple graph of maximum degree at most three, without changing its genus polynomial. The theorem follows. 
\end{proof}

\begin{rem}
By Theorem \ref{thm:full-density}, the zeros of genus polynomials are dense in the complex plane, and hence also dense on the real axis. That is, a real number $a$ is approached by nonreal zeros $\zeta_k$ of polynomials of varying graphs, with $\operatorname{Re}\zeta_k\to a$ and $\operatorname{Im}\zeta_k\to0$. 
However, this does not imply that genus polynomials have positive real zeros. Indeed, by \eqref{eq:positive-axis-nonvanishing}, every real zero is nonpositive.
\end{rem}

\section{Concluding Remarks}

This paper studies the genus distributions of cubic outerplanar graphs and the zeros of their genus polynomials. Using the characteristic-tree construction and the subforest matching-number polynomial, we relate the matching structure of a tree to the genus distribution of the corresponding cubic outerplanar graph. We construct an infinite family of simple 2-connected subcubic outerplanar graphs, each with a genus polynomial that has a zero with positive real part. We also prove that the zeros of genus polynomials of simple subcubic outerplanar graphs are dense in the complex plane and exhibit a graph in this class with a non-log-concave genus distribution. These results provide new examples of non-log-concavity under strong structural restrictions. We hope that they will be useful in further studies of the stability of genus polynomials and the distribution of their zeros.

Computing the genus distribution of a graph is generally a difficult problem. The following questions concern the asymptotic density of graphs with non-log-concave genus distributions, the structural conditions that force non-log-concavity, and the possible roles of vertex connectivity and edge connectivity.

Chen and Wang~\cite[p.~145]{ChenWang2017} used their embedding-distribution
program to verify that the orientable genus distribution of every
$2$-connected cubic outerplanar graph with fewer than $33$ vertices
is log-concave. These computations suggest that non-log-concavity
may be rare in the random graph models below.

\begin{prob}
For each $n\geq 3$, let $G_n$ be chosen uniformly at random
from the set of simple $2$-connected outerplanar graphs
on the labelled vertex set $[n]=\{1,\ldots,n\}$ with maximum
degree at most $3$.
\begin{enumerate}
\item[(i)] As $n\to\infty$, does the probability that $G_n$
has a non-log-concave orientable genus distribution converge?
If so, is the limit zero?
\item[(ii)] For each fixed $\alpha\in(0,1/2)$, does the
conditional probability of this event, given that $G_n$ has
exactly $\lfloor\alpha n\rfloor$ chords of its unique
Hamiltonian cycle, converge as $n\to\infty$?
If so, what is the limit as a function of $\alpha$?
\end{enumerate}
\end{prob}

\begin{prob}
For each fixed $p\in(0,1)$, let $G_n$ be an Erd\H{o}s--R\'enyi
random graph $G(n,p)$ conditioned on being connected.
Does the probability that $G_n$ has a non-log-concave genus
distribution converge as $n\to\infty$? If so, determine the
limit as a function of $p$.
\end{prob}

\begin{prob}
Which classes of graphs exhibit non-log-concavity of their
genus distributions as a general phenomenon? In particular,
under what structural conditions on a graph class can one
guarantee the existence of infinitely many graphs whose
genus distributions are not log-concave?
\end{prob}

\section*{Acknowledgements}

Yichao Chen is supported by National Natural Science Foundation of China  (No. 12271392). Yan Yang is supported by
National Natural Science Foundation of China (No. 12371350).

\section*{Declaration of Generative AI and AI-Assisted Technologies}

This work began with the authors' study of graphs with
non-log-concave genus distributions using the recursive formulas
for the genus distributions of cubic outerplanar graphs.
They used AI systems as auxiliary tools for mathematical
discussions, examining mathematical arguments, and improving
the presentation of the manuscript.  The authors take full responsibility for the
content of the manuscript.

\section*{Conflict of Interest}

The authors declare that they have no conflict of interest.


\begin{thebibliography}{99}

\bibitem{BendjeddouHardiman2025}
A.~Bendjeddou and L.~Hardiman,
Lorentzian polynomials and the independence sequences of graphs,
\emph{Bull. Lond. Math. Soc.} \textbf{57} (2025), no.~4, 1305--1323.
\url{https://doi.org/10.1112/blms.70031}.

\bibitem{CarrDhaliwalMohar2025}
M.~Carr, V.~Dhaliwal, and B.~Mohar,
Genus polynomials of cubic graphs with non-real roots,
\emph{Ann. Comb.} \textbf{29} (2025), 885--892.
\url{https://doi.org/10.1007/s00026-025-00754-1}.

\bibitem{ChenGrossRieper1994}
J.~Chen, J.~L.~Gross, and R.~G.~Rieper,
Overlap matrices and total imbedding distributions,
\emph{Discrete Math.} \textbf{128} (1994), 73--94.
\url{https://doi.org/10.1016/0012-365X(94)90105-8}.

\bibitem{Chen2008}
Y.~Chen,
A note on a conjecture of S.~Stahl,
\emph{Canad. J. Math.} \textbf{60} (2008), no.~4, 958--959.
\url{https://doi.org/10.4153/CJM-2008-040-2}.

\bibitem{ChenLiu2010}
Y.~Chen and Y.~Liu,
On a conjecture of S.~Stahl,
\emph{Canad. J. Math.} \textbf{62} (2010), no.~5, 1058--1059.
\url{https://doi.org/10.4153/CJM-2010-058-4}.

\bibitem{ChenGrossMansour2015}
Y.~Chen, J.~L.~Gross, and T.~Mansour,
Log-concavity of genus distributions for circular ladders,
\emph{Math. Nachr.} \textbf{288} (2015), nos.~17--18, 1952--1969.
\url{https://doi.org/10.1002/mana.201400229}

\bibitem{CGMTLinear2020}
Y.~Chen, J.~L.~Gross, T.~Mansour, and T.~W.~Tucker,
Recurrences for the genus polynomials of linear sequences of graphs,
\emph{Math. Slovaca} \textbf{70} (2020), no.~3, 505--526.
\url{https://doi.org/10.1515/ms-2017-0368}.

\bibitem{CGMTLadder2020}
Y.~Chen, J.~L.~Gross, T.~Mansour, and T.~W.~Tucker,
Genus polynomials of ladder-like sequences of graphs,
\emph{J. Algebr. Comb.} \textbf{52} (2020), no.~2, 137--155.
\url{https://doi.org/10.1007/s10801-019-00897-4}.

\bibitem{ChenWang2017}
Y.~Chen and T.~Wang,
Recursive formulas for embedding distributions of cubic outerplanar graphs,
\emph{Australas. J. Combin.} \textbf{68} (2017), no.~1, 131--146.
\url{https://ajc.maths.uq.edu.au/v68.p131}.

\bibitem{ChenYangDraft}
Y.~Chen and Y.~Yang,
\emph{Density of Genus-Polynomial Zeros for Bouquets and Dipoles},
manuscript, 2026.

\bibitem{Gross2011}
J.~L.~Gross,
Genus distributions of cubic outerplanar graphs,
\emph{J. Graph Algorithms Appl.} \textbf{15} (2011), no.~2, 295--316.
\url{https://doi.org/10.7155/jgaa.00227}.

\bibitem{Gross1989}
J.~L.~Gross, D.~P.~Robbins, and T.~W.~Tucker,
Genus distributions for bouquets of circles,
\emph{J. Combin. Theory Ser. B} \textbf{47} (1989), no.~3, 292--306.
\url{https://doi.org/10.1016/0095-8956(89)90030-0}.

\bibitem{GMTW2015}
J.~L.~Gross, T.~Mansour, T.~W.~Tucker, and D.~G.~L.~Wang,
Log-concavity of combinations of sequences and applications to genus distributions,
\emph{SIAM J. Discrete Math.} \textbf{29} (2015), no.~2, 1002--1029.
\url{https://doi.org/10.1137/140978867}.

\bibitem{GMTWRingel2015}
J.~L.~Gross, T.~Mansour, T.~W.~Tucker, and D.~G.~L.~Wang,
Log-concavity of the genus polynomials of Ringel ladders,
\emph{Electron. J. Graph Theory Appl.} \textbf{3} (2015), no.~2, 109--126.
\url{https://doi.org/10.5614/ejgta.2015.3.2.1}.

\bibitem{GMTW2016}
J.~L.~Gross, T.~Mansour, T.~W.~Tucker, and D.~G.~L.~Wang,
Combinatorial conjectures that imply local log-concavity of graph genus polynomials,
\emph{European J. Combin.} \textbf{52} (2016), 207--222.
\url{https://doi.org/10.1016/j.ejc.2015.10.002}.

\bibitem{GrossTucker1987}
J.~L.~Gross and T.~W.~Tucker,
\emph{Topological Graph Theory},
Wiley-Interscience, New York, 1987.

\bibitem{HarerZagier1986}
J.~Harer and D.~Zagier,
The Euler characteristic of the moduli space of curves,
\emph{Invent. Math.} \textbf{85} (1986), no.~3, 457--485.
\url{https://doi.org/10.1007/BF01390325}.

\bibitem{Jackson1987}
D.~M.~Jackson,
Counting cycles in permutations by group characters, with an application to a topological problem,
\emph{Trans. Amer. Math. Soc.} \textbf{299} (1987), no.~2, 785--801.
\url{https://doi.org/10.1090/S0002-9947-1987-0869231-9}.

\bibitem{JerrumPatel2026}
M.~Jerrum and V.~Patel,
Zero-free regions for the independence polynomial on restricted graph classes,
\emph{J. Lond. Math. Soc. (2)} \textbf{113} (2026), no.~2, e70458.
\url{https://doi.org/10.1112/jlms.70458}.

\bibitem{KL93}
J.~H.~Kwak and J.~Lee,
Genus polynomials of dipoles,
\emph{Kyungpook Math. J.} \textbf{33} (1993), no.~1, 115--125.

\bibitem{LiuWang2007}
L.~L.~Liu and Y.~Wang,
A unified approach to polynomial sequences with only real zeros,
\emph{Adv. Appl. Math.} \textbf{38} (2007), no.~4, 542--560.
\url{https://doi.org/10.1016/j.aam.2006.02.003}.

\bibitem{MoharSiMEGG2026}
B.~Mohar,
Genus distributions of cubic graphs,
talk at the workshop
\emph{SiMEGG: Structure in Matroids, Embedded Graphs and Graphs},
International Centre for Mathematical Sciences,
Edinburgh, June 30, 2026.
Slides:
\url{https://icms.ac.uk/wp-content/uploads/2025/05/BojanMohar.pdf}.
Workshop webpage:
\url{https://icms.ac.uk/activities/workshop/simegg-structure-in-matroids-embedded-graphs-and-graphs/}.

\bibitem{Mohar2026}
B.~Mohar,
Strong log-convexity of genus sequences,
\emph{J. Combin. Theory Ser. B} \textbf{178} (2026), 164--179.
\url{https://doi.org/10.1016/j.jctb.2025.12.005}.

\bibitem{OkPerrett2018}
S.~Ok and T.~J.~Perrett,
Density of real zeros of the Tutte polynomial,
\emph{Combin. Probab. Comput.} \textbf{27} (2018), no.~3, 398--410.
\url{https://doi.org/10.1017/S0963548318000019}.

\bibitem{PerrettThomassen2018}
T.~J.~Perrett and C.~Thomassen,
Density of chromatic roots in minor-closed graph families,
\emph{Combin. Probab. Comput.} \textbf{27} (2018), no.~6, 988--998.
\url{https://doi.org/10.1017/S0963548318000184}.

\bibitem{PetersRegts2020}
H.~Peters and G.~Regts,
Location of zeros for the partition function of the Ising model on bounded degree graphs,
\emph{J. Lond. Math. Soc. (2)} \textbf{101} (2020), no.~2, 765--785.
\url{https://doi.org/10.1112/jlms.12286}.

\bibitem{RadchenkoRodriguezVillegas2021}
D.~Radchenko and F.~Rodriguez Villegas,
Independence polynomials and hypergeometric series,
\emph{Bull. Lond. Math. Soc.} \textbf{53} (2021), no.~6, 1834--1848.
\url{https://doi.org/10.1112/blms.12545}.

\bibitem{Sokal2001}
A.~D.~Sokal,
Bounds on the complex zeros of (di)chromatic polynomials and Potts-model partition functions,
\emph{Combin. Probab. Comput.} \textbf{10} (2001), no.~1, 41--77.
\url{https://doi.org/10.1017/S0963548300004612}.

\bibitem{Sokal2004}
A.~D.~Sokal,
Chromatic roots are dense in the whole complex plane,
\emph{Combin. Probab. Comput.} \textbf{13} (2004), no.~2, 221--261.
\url{https://doi.org/10.1017/S0963548303006023}.

\bibitem{Stahl1997}
S.~Stahl,
On the zeros of some genus polynomials,
\emph{Canad. J. Math.} \textbf{49} (1997), no.~3, 617--640.
\url{https://doi.org/10.4153/CJM-1997-029-5}.

\bibitem{Stahl2008}
S.~Stahl,
Erratum: On the zeros of some genus polynomials,
\emph{Canad. J. Math.} \textbf{60} (2008), no.~4, 960.
\url{https://doi.org/10.4153/CJM-2008-041-0}.

\bibitem{SteinShakarchi2003}
E.~M.~Stein and R.~Shakarchi,
\emph{Complex Analysis},
Princeton Lectures in Analysis, vol.~II,
Princeton University Press, Princeton, NJ, 2003.
\end{thebibliography}
\end{document}